\documentclass{article}
\usepackage{amsmath,amssymb,amsthm,mathtools}
\usepackage{enumitem}
\usepackage{hyperref}
\usepackage[colorinlistoftodos,textsize=footnotesize]{todonotes}

\usepackage[most]{tcolorbox}

\newtcolorbox{researchnote}{
  colback=yellow!6,
  colframe=black!45,
  fonttitle=\bfseries,
  title=Research note (not part of the paper),
  breakable
}

\newtheorem{theorem}{Theorem}[section]
\newtheorem{lemma}[theorem]{Lemma}

\newtheorem{corollary}[theorem]{Corollary}
\theoremstyle{definition}

\newcommand{\Z}{\mathbb Z}
\newcommand{\Q}{\mathbb Q}
\newcommand{\F}{\mathbb F}

\newcommand{\ICW}{\mathrm ICW}
\newcommand{\CW}{\operatorname{CW}}
\newcommand{\SDS}{\operatorname{SDS}}
\newcommand{\Gal}{\operatorname{Gal}}
\newcommand{\Fix}{\operatorname{Fix}}
\newcommand{\eps}{\varepsilon}

\newcommand{\lcm}{\operatorname{lcm}}

\newcommand{\br}[1]{\langle {#1} \rangle }
\newcommand{\bbr}[1]{\mathbf {\langle {#1} \rangle }}

\title{Character Contractions for
Circulant Weighing Matrices and Signed Difference Sets}
\author{Daniel M. Gordon\\
  IDA Center for Communications Research-La Jolla\\
  4320 Westerra Court\\
  San Diego, CA 92121, USA\\
  \texttt{dmgordo@gmail.com}
}
\date{}

\begin{document}
\maketitle

\begin{abstract}
A $(v,k,\lambda)$-signed difference set is equivalent to a group ring element
in $\Z[G]$ with coefficients in $\{0,\pm1\}$
satisfying
\[
AA^{(-1)}=n+\lambda G,
\]
where $n=k-\lambda$.
If $G$ is cyclic and $\lambda=0$, then $A$ is a circulant weighing matrix $\CW(v,k)$.

Motivated by recent work of Tan on circulant weighing matrices, 
we investigate existence questions for signed difference sets and circulant
weighing matrices, obtaining a number of new existence and nonexistence
results.
In particular, we construct a new infinite family of cyclic signed difference
sets, using almost difference sets coming from contractions of Singer
difference sets.  We also show that a construction of Arasu and Dillon gives
proper circulant weighing matrices, and construct a new proper $\CW(146,64)$.
\end{abstract}

\section{Introduction}

Let $G$ be an abelian group of order $v$, and let
\[
 A=\sum_{g\in G}a_g g\in\Z[G],\qquad a_g\in\{0,\pm1\}.
\]
A signed difference set with parameters $(v,k,\lambda)$ satisfies
\begin{equation}\label{eq:SDS}
 AA^{(-1)}=n+\lambda G,
\end{equation}
where $n=k-\lambda$ and $G=\sum_{g\in G}g$.  

A circulant $v \times v$ matrix $M$ with coefficients in $\{0,\pm 1\}$ is a circulant weighing matrix $\CW(v,k)$ 
if it satisfies  $M M^T = kI$.  This 
is equivalent to an element $A\in\Z[C_v]$ satisfying
\begin{equation}\label{eq:CW}
 AA^{(-1)}=k,
\end{equation}
and so is a signed difference set with $\lambda=0$.

The starting point for the present work is Tan's recent use of characters of contraction
kernels in the circulant weighing matrix problem~\cite{Tan2026}.  Her arguments show how information lost
under ordinary contraction can be retained in cyclotomic integer coefficients.  We use the
same point of view systematically, isolate a fixed-subgroup congruence that applies after a
suitable generalized multiplier normalization, and extend the computational architecture to
signed difference sets.

The principal character distinguishes \eqref{eq:SDS} and \eqref{eq:CW}, but every nonprincipal character
annihilates the $\lambda G$ term in \eqref{eq:SDS}.  Consequently both problems lead to the
same cyclotomic norm equation after a nonprincipal character is applied to a contraction
kernel.

Signed difference sets were introduced in~\cite{Gordon2023SDS}; subsequent
constructions of He, Chen and Ge appear in~\cite{HeChenGe2024}.  
Very recent work of He and Wu~\cite{HeWu2026} gives a useful preliminary
obstruction directly from the full-group character equation:

\begin{theorem}\cite[Theorem 3.2]{HeWu2026}
Let $G$ be a finite abelian group with exponent $E$.  Suppose there exists an
integer $m>1$, a rational prime $p$, and integer $j \geq 1$ such that
$m|E$ and $p^j \equiv -1 \pmod m$, and the valuation $\nu_p(k-\lambda)$ is
odd. Then no $(v,k,\lambda)$-SDS exists in $G$.
\end{theorem}

They also develop complementary direct-character and support-refined
quotient obstructions, together with new noncyclic constructions.  The
principal difference in the signed difference set setting is that a surviving
character image must still lift to coefficients in $\{0,\pm1\}$ with prescribed
support and augmentation.  This additional information is often strong enough
to eliminate character solutions, but it also makes the method constructive: in
several cases the character search led directly to new cyclic signed difference
sets.
With this, He and Wu were able to settle 45,364 of the 67,823 open parameters in
\cite[version of April 24, 2026, commit \texttt{e3bf810}]{GordonSDSRepository}. 

At the end of 2026, after this paper was written, the author started receiving
further results from a variety of people looking at these existence problems
with the help of AI.  In particular, \cite{ADDJ} and \cite{schneider} settled
most of the remaining open signed difference set parameters, constructing many
new ones.  New circulant weighing matrices are given in \cite{barbier}
and \cite{sitjar}; these have been added to Tables~\ref{tab:properizations} and
\ref{tab:proper-cw-revised}, and all the results have been added to the online databases.

\subsection*{Main results}

The theoretical core is the fixed-subgroup norm congruence of Theorem~\ref{thm:fixed}.
A second fixed-subgroup identity, Theorem~\ref{thm:fixedineq}, is especially effective
when multiplier orbits are invariant under translation by the fixed subgroup.

For circulant weighing matrices we prove the following new nonexistence cases; the relation with Tan's
results is discussed in Section~\ref{sec:CW}.  

\begin{theorem}\label{thm:CWmain}
A proper $\CW(146,64)$ exists.  None of 
\[
 \CW(112,36),\qquad \CW(117,36),\qquad \CW(195,36),\qquad \CW(156,81)
\]
exist.
\end{theorem}

Using these methods, 122 circulant weighing matrix and 73 signed
difference set parameters were shown not to exist.

For signed difference sets we have the following constructive results:

\begin{theorem}\label{thm:SDSexist}
There exist cyclic signed difference sets with parameters
\[
 \SDS(79,61,38),\qquad
 \SDS(120,51,2),\qquad
 \SDS(222,69,20).
\]
\end{theorem}

\begin{theorem}\label{thm:SDSfamily}
Let $q>4$ be a prime power, $q \equiv 1 \pmod 3$.  Then there exists a cyclic
signed difference set with parameters
\[
 \left(
   \frac{q^2+q+1}{3},
   \frac{q^2-2q+4}{3},
   \frac{q^2-5q+4}{3}
 \right).
\]
\end{theorem}

\section{Group ring framework and character contractions}\label{sec:gpring}

Let $K=G\times H$, where $G$ has order $m$ and $H$ is cyclic of order $u$, and let
$A\in\Z[K]$.  
Let $\rho$ be the contraction $K \longrightarrow G$,
$\chi$ be a character of $H$, the kernel of $\rho$, and 
write
\[
A = \sum_{g \in G} \sum_{h \in H} a_{g,h} (g,h) \in \Z [G \times H].
\]
For a fixed $g \in G$, call the vector $(a_{g,h})_{h \in H}$ the $H$-fiber over $g$.
Define
\[
 A_\chi = (\operatorname{id}\times\chi)(A) = \sum_{g \in G} \left( \sum_{h \in H}
 a_{g,h} \chi(h) \right) g.
\]

Then $A_\chi\in\Z[\zeta_u][G]$; more precisely, if $\chi$ has order $d$,
then $A_\chi\in\Z[\zeta_d][G]$.

For cyclotomic coefficients, define
\[
 A^{(-1)}=\sum \overline{a_g}g^{-1}.
\]
and write
\[
C_A(s) = \left[A A^{(-1)}\right]_s = \sum_{g \in G} a_g \overline{a_{s^{-1}g}}
\]
for the
coefficient of \(s\) in \(AA^{(-1)}\), the periodic correlation of $A$ at $s$.

We use Tan's character-evaluation lemma:

\begin{lemma}\cite[Lemma~2.5]{Tan2026}
Suppose $A$ as above satisfies
$AA^{(-1)}=n$.  Then 
\begin{equation}\label{eq:char_eval}
 A_\chi A_\chi^{(-1)}=n.
\end{equation}
\end{lemma}

For a signed difference set,
(\ref{eq:char_eval}) holds
for every nonprincipal character $\chi$, since such a character annihilates the
group-sum term in \eqref{eq:SDS}.

Applying the principal character of the contraction kernel \(H\) to each fiber
simply sums its coefficients, and hence gives the ordinary contracted
group ring element. 
Nonprincipal characters of \(H\) retain additional
information about the distribution of coefficients within each fiber.

Let $\eps:\Z[G] \rightarrow \Z$ be the augmentation map
\[
\eps \left( \sum_{g \in G} a_g g \right) = \sum_{g \in G} a_g.
\]
Applying this map to an SDS gives
\begin{equation}\label{eq:SDSaug}
 s^2=k+(v-1)\lambda,
\end{equation}
where $s=\eps(A)$.  Thus if $P$ and $N$ are the positive and negative supports,
\[
 |P|+|N|=k,\qquad |P|-|N|=s.
\]
These equations are used at the final lifting stage.

\subsection{The $C_3$ fiber and Eisenstein coefficients}

An important special case will be $H = C_3$.
Let $\omega$ be a primitive cube root of
unity.  A simple calculation shows:

\begin{lemma}\label{lem:c3}
A ternary
fiber $(a_0,a_1,a_2)\in\{0,\pm1\}^3$ gives the pair
\[
 b=a_0+a_1+a_2,\qquad e=a_0+a_1\omega+a_2\omega^2.
\]
The possible norms of $e$ are
\[
N(e)\in\{0,1,3,4\}.
\]
Moreover the pair $(b,e)$ determines the fiber uniquely.   
\end{lemma}

 This simple fact is one reason
$C_3$ kernels are particularly useful: a principal contraction together with an Eisenstein
character image can be lifted fiber by fiber without ambiguity.

\section{Multipliers and fixed subgroups}



A classical multiplier theorem is from McFarland's thesis; see Result 3.2 of
\cite{Tan2018}.

\begin{theorem}\label{thm:mcfmult}
  Let $G$ be a finite abelian group of order $v$ and exponent $e$. 
For $D \in \Z[G]$ such that
\[
D D^{(-1)} \equiv n \bmod G
\]
where $\gcd(v,n)=1$, let
\[
n = p_1^{e_1} \cdots p_s^{e_s} 
\]
where the $p_i$'s are distinct primes.  Let $t$ be an integer with
$\gcd(v,t)=1$, and suppose there are integers $f_1,\ldots,f_s$ such
that
\[
t \equiv p_1^{f_1}  \equiv  \cdots  \equiv  p_s^{f_s}  \bmod e.
\]
Then $t$ is a multiplier of $D$, and some translate of $D$ is fixed by $t$.
\end{theorem}

For a positive integer $u$ and $\gcd(t,u)=1$, let
\[
    \sigma_t\in\operatorname{Gal}(\Q(\zeta_u)/\Q)
\]
denote the automorphism defined by
\[
    \sigma_t(\zeta_u)=\zeta_u^t.
\]

For $X=\sum_{g\in G}a_g g\in\Z[\zeta_u][G]$
and $\gcd(t,u|G|)=1$, following Tan~\cite{Tan2026},
we write
\[
    X^{(t)}=\sum_{g\in G}\sigma_t(a_g)g^t.
\]
This generalized multiplier action operates on
both the group elements and the cyclotomic coefficients.

We say that $t$ satisfies the {\em decomposition-group condition} if, for every
prime $p\mid n$, the automorphism $\sigma_t$ fixes every prime ideal above
$p$ in 
$\Q(\zeta_v)$.
The following lemma, a more general version of Lemma 5.1 of \cite{Tan2026},
will help us see when this occurs.  See Chapter 2 of
\cite{washington2012introduction} for details about cyclotomic fields.

\begin{lemma}\label{lem:decomposition}
Let $m$ be a positive integer, let $p$ be a prime,
and write
\[
    m=p^a m',\qquad \gcd(p,m')=1,
\]
where $a\geq0$. Suppose that $\gcd(t,m)=1$,
and let $\sigma_t$ be the automorphism of
$K=\Q(\zeta_m)$ defined by
$\sigma_t(\zeta_m)=\zeta_m^t$.

Then $\sigma_t$ 
fixes every
prime ideal $\mathfrak{P}$ of $K$ above $p$ if and only if
\begin{equation}\label{eq:tpj}
t\equiv p^j\pmod{m'}
\end{equation}
for some integer $j\geq0$. If $m'=1$, this
condition is understood to hold automatically.

\end{lemma}

\begin{proof}
Write
\[
    K_1=\Q(\zeta_{p^a}),\qquad
    K_2=\Q(\zeta_{m'}),
\]
so that $K=K_1K_2$. If $a=0$, take $K_1=\Q$.
Since $\gcd(p,m')=1$, 

The prime $p$ is totally ramified in $K_1$
and unramified in $K_2$, so
\[
\Gal(K/\mathbb Q)
\cong(\mathbb Z/p^a\mathbb Z)^\times
\times(\mathbb Z/m'\mathbb Z)^\times,
\]
and the decomposition group at \(p\) is
\[
(\mathbb Z/p^a\mathbb Z)^\times
\times\langle p\bmod m'\rangle.
\]
Consequently, \(\sigma_t\) belongs to this group if and only if 
\eqref{eq:tpj} holds.
Since the extension is abelian, the decomposition groups at all primes above \(p\) coincide.
\end{proof}

The following is Tan's generalized multiplier theorem~\cite[Result 2.4]{Tan2026}.

\begin{theorem}\label{thm:mult2}
Let $X\in\Z[\zeta_u][G]$ for a positive integer $u$, 
and suppose $XX^{(-1)}=n$ with $n>0$ and $\gcd(n,|G|)=1$.  
Let $v=\lcm(u,\exp(G))$, and suppose that
$\gcd(t,u|G|)=1$.  
If $t$ satisfies the decomposition-group condition,
then
\[
X^{(t)} = \eta gX
\]
for some $g \in G$ and some root of unity $\eta = \pm \zeta_u^a$.
\end{theorem}




\begin{corollary}\label{cor:normalize-multiplier}
Let $p$ be an odd prime, $u$ be a positive integer with $\gcd(u,p)=1$, and let $G$ be an
abelian $p$-group.  Suppose
$X\in\mathbb Z[\zeta_u][G]$ has nonzero augmentation and
$t$ is a multiplier of $X$ such that
\[
 t\equiv1\pmod u,\qquad \gcd(t-1,p)=1.
\]
Then a translate $Y$ of $X$ satisfies
\[
        Y^{(t)}=Y.
\]
\end{corollary}


With the additional coprimality hypothesis $\gcd(t-1,p)=1$, Tan's proof uses
the norm equation only to ensure that the augmentation is nonzero.  The same
normalization argument therefore applies to any such group ring element with
nonzero augmentation, including the SDS character images considered here.


The next observation follows from the elementary fact that, under the action of
a group of prime order $q$, every nonfixed orbit has size $q$.  Applied
coefficientwise, this gives a useful congruence supported on
the fixed subgroup.

\begin{theorem}[Fixed-subgroup norm congruence]\label{thm:fixed}
Let $G$ be a finite abelian group, and
\[
 E=\sum_{g\in G}e_g g\in\Z[\zeta_u][G],\qquad EE^{(-1)}=n.
\]
Let $\phi\in\operatorname{Aut}(G)$ have prime order $q$, and suppose
$e_{\phi(g)} = e_g$ for $g \in G$.
Put $F=\Fix(\phi)$ and $E_F=\sum_{g\in F}e_gg$.  Then
\begin{equation}\label{eq:fixedcong}
 E_FE_F^{(-1)}\equiv n\pmod{q\Z[\zeta_u][F]}.
\end{equation}
\end{theorem}

\begin{proof}
Fix $x\in F$.  In the coefficient of $x$ in $EE^{(-1)}$, the group $\langle\phi\rangle$
acts on the summation indices.  Every nonfixed orbit has size $q$, and invariance makes its
$q$ summands equal.  These contributions vanish modulo $q$, leaving exactly the correlation
inside $F$.
\end{proof}

\begin{corollary}\label{cor:onefixed}
If $F=\{1_G\}$, then
\[
N( e_{1_G})\equiv n\pmod{q}.
\]
\end{corollary}


A stronger statement is available in a common orbit geometry arising in the SDS
computations.

\begin{theorem}[Fixed-subgroup identity]\label{thm:fixedineq}
Under the hypotheses of Theorem~\ref{thm:fixed}, put
\[
q_F=\sum_{f\in F}|e_f|^2.
\]
Suppose in addition that every $\langle\phi\rangle$-orbit in
$G\setminus F$ is invariant under translation by $F$. 
Then, for every $s\in F\setminus\{1_G\}$,
\[
C_{E_F}(s)=q_F-n,
\]
and consequently
\begin{equation}\label{eq:fixedineq}
|\varepsilon(E_F)|^2
 =|F|q_F-(|F|-1)n\ge0.
\end{equation}
\end{theorem}

\begin{proof}
Write $E=\sum_{g \in G} e_g g$, 
$C_E(s) = \sum_{g \in G} e_g \overline{e_{s^{-1}g}}$, 
and let $O$ be a multiplier orbit outside $F$ with constant
coefficient $e_O$.

For $s\in F$, the assumption $sO=O$ means that $g \mapsto sg$ permutes $O$.
Therefore $e_{s^{-1}g} = e_O = e_g$ for every $g \in O$, so
\begin{eqnarray*}
  \sum_{g \in O} e_g \overline{e_{s^{-1}g}} & = & \sum_{g \in O} e_O \overline{e_O} \\
 & = & |O| N(e_O) \\
 & = &   \sum_{g \in O} e_g \overline{e_{g}}.
\end{eqnarray*}
Summing over all outside orbits shows that their total contribution to $C_E(s)$
equals their contribution to $C_E(1_G)$.
The total contribution from the nonfixed orbits is
therefore $n-q_F$.  
As the full nonzero correlation is zero,
$C_{E_F}(s)=q_F-n$.  Summing the $|F|$ correlations of $E_F$ gives
\[
 N(\eps(E_F))=\sum_{s\in F} C_{E_F}(s)
 =q_F+(|F|-1)(q_F-n),
\]
which is \eqref{eq:fixedineq}; nonnegativity is immediate.
\end{proof}

\section{Nonexistence Results}

In this section we apply the above methods to
nonexistence of various parameters of circulant weighing matrices and signed
difference sets.
As in Section~\ref{sec:gpring}, we take $v=mu$, where $u$ is the order of the
cyclic subgroup $H$ that is the kernel of the contraction map.

\subsection{Applications to circulant weighing matrices}\label{sec:CW}

Existence questions for circulant weighing matrices, particularly for $v \leq
200$ and $k \leq 100$, have a richer history than SDS 
(see  \cite{ArasuGordonZhang2021}, \cite{strassler},
\cite{Tan2018}), so we give proofs of some of the remaining open cases here.

Tan~\cite{Tan2026} proved the nonexistence of
\[
\begin{gathered}
\CW(105,36),\ \CW(140,36),\ \CW(116,49),\ \CW(120,49),\ \CW(192,49),\\
\CW(140,64),\ \CW(180,64),\ \CW(196,64).
\end{gathered}
\]
Her weight-$36$ arguments use nonprincipal characters of contraction kernels, while the weight-$64$
arguments use a faithful $C_4$ character followed by a generalized multiplier.  
In this section we prove the nonexistence of some more parameters.

\begin{theorem}
  No $\CW(112,36)$ exists.
\end{theorem}

\begin{proof}
Write $C_{112}\cong C_7\times C_{16}$.  Successive characters of orders $2$, $4$, $8$, and $16$
reduce the possible fibers.  The order-$8$ stage leaves four exact character patterns, forming one
Galois orbit.  At the faithful order-$16$ stage take the generalized multiplier
$t=81$.  Since
\[
81\equiv1\pmod{16},\qquad81\equiv4\pmod7,
\]
the decomposition-group condition holds by Lemma~\ref{lem:decomposition}.
The action on $C_7$ has order $3$ and fixes only $0$.  
Hence Corollary~\ref{cor:onefixed} gives
\[
N(e_1) = e_1\overline{e_1}\equiv36\equiv0\pmod{3\Z[\zeta_{16}]}.
\]
The exact lower-character enumeration leaves 288 locally possible faithful-character values at the
fixed fiber.  Direct calculation shows that none satisfies this congruence.  
\end{proof}


\begin{theorem}
No $\CW(117,36)$ exists.
\end{theorem}

\begin{proof}
Suppose that $A$ is a $\CW(117,36)$. Write
\[
    C_{117}\cong C_{13}\times C_9,
\]
with generators $x$ and $y$, respectively.

The principal and order-$3$ character contractions
give $606$ admissible order-$3$ images. Under the
residual equivalences, these reduce to $11$
representatives, distributed as $1+1+9$ among
the three integral contraction types.

Apply the faithful character
$y\mapsto\zeta_9$. This gives
\[
    E=\sum_{i=0}^{12}e_i x^i
       \in\mathbb Z[\zeta_9][C_{13}],
    \qquad EE^{(-1)}=36.
\]

For the generalized multiplier $t=16$, 
since $16=2^4$ and $16 \equiv 3 \pmod{13}$, 
the decomposition-group condition holds by Lemma~\ref{lem:decomposition}.
Thus Theorem~\ref{thm:mult2} gives
\[
    E^{(16)}=\eta x^bE,
    \qquad
    \eta=\pm\zeta_9^a,
\]
for some $b\in\mathbb Z/13\mathbb Z$ and
$0\leq a<9$.

Since $16\equiv3\pmod{13}$ and
$16\equiv7\pmod9$, the action is
\[
    E^{(16)}
      =\sum_{i=0}^{12}\sigma_{16}(e_i)x^{3i},
    \qquad
    \sigma_{16}(\zeta_9)=\zeta_9^7.
\]
The induced permutation of the positions is
$i\mapsto3i-b$. Since $3-1$ is invertible
modulo $13$, this permutation has a unique
fixed point and four orbits of length $3$.

The scalar $\eta$ can be reduced to six
possibilities. Indeed, replacing $E$ by
$\zeta_9^cE$ changes the multiplier scalar by
\[
    \eta\longmapsto\eta\zeta_9^{6c}.
\]
The factors $\zeta_9^{6c}$ range over the
cube roots of unity, so it suffices to take
\[
    \eta=\pm\zeta_9^a,\qquad a=0,1,2.
\]
The corresponding phase changes are included
in the residual equivalences of the
order-$3$ contractions.

For each of the $11$ representatives, the
exact search considers all $13$ possible
fixed points of the affine multiplier action
and all six normalized scalar values.
There are therefore
\[
    11\cdot13\cdot6=858
\]
search cases.

Within each case, the multiplier equation
determines the coefficients on each nonfixed
orbit from one seed, subject to the consistency
condition obtained by iterating the action
three times. The fixed-point coefficient
satisfies its corresponding multiplier equation.

The search enumerates the admissible seeds,
requiring compatibility with the integral
and order-$3$ contractions and with the
coefficient restrictions arising from the
original $\{0,\pm1\}$ array. It then imposes
the identity coefficient and all six
independent nonzero autocorrelation equations,
using exact arithmetic in $\mathbb Z[\zeta_9]$.

No faithful-character image survives.
This contradicts the existence of $A$,
and proves the theorem.
\end{proof}

\begin{theorem}
No $\CW(195,36)$ exists.
\end{theorem}

\begin{proof}
Write $C_{195}\cong C_{65}\times C_3$.  Exact integral contraction gives two normalized
multiplier-fixed contractions.  Applying the nonprincipal $C_3$ character gives
\[
 E\in\Z[\omega][C_{65}],\qquad EE^{(-1)}=36.
\]
The generalized multiplier $t=16$ satisfies
$16\equiv1\pmod3$, so $\sigma_{16}$ fixes
$\mathbb Z[\omega]$ pointwise. 
Thus $E^{(16)}$
is obtained simply by multiplying the positions
in $C_{65}$ by $16$.
Since $16=2^4$ and $16\equiv 3^4\pmod{65}$,
the decomposition-group condition follows from Lemma~\ref{lem:decomposition}.
Compatibility with the two normalized contractions fixes the residual group scalar.

For each contraction there are 2040 support-orbit patterns.  The exact character search examines
$96{,}500{,}160$ normalized phase assignments for each contraction; after augmentation and correlation
filters, no Eisenstein character image survives.  
\end{proof}


\begin{theorem}
  No $\CW(156,81)$ exists.
\end{theorem}

\begin{proof}
Write $C_{156}\cong C_{52}\times C_3$.  Exact enumeration gives 264 multiplier-fixed integral
contractions, forming 33 affine equivalence classes.  The nonprincipal $C_3$ character gives
\[
 E\in\Z[\omega][C_{52}],\qquad EE^{(-1)}=81.
\]
We use $t=55$, which is $1\pmod 3$ and $3 \pmod {52}$, so the
decomposition-group condition follows. Because the group
factor is not removed by the usual coprime normalization, the exact search checks all 52 affine
multiplier shifts for every contraction class.

For every admissible Eisenstein image the principal sum together with the $C_3$ character determines
each ternary fiber uniquely.  A program reconstructed the full length-$156$ sequence and
checked all correlations directly.  No lift was found for any of the 33 classes. 
\end{proof}


\subsubsection{Elementary multiplier-orbit eliminations}

A separate systematic scan of the current CW database applies the ordinary prime-power multiplier
to parameters of square prime-power weight.  Many open cases are eliminated because multiplier-orbit
sizes cannot sum to the required support, or because no signing of such a support has augmentation
$\pm\sqrt n$.  These calculations resolve 118 database entries in the 
repository~\cite[version of April 24, 2026, commit \texttt{5b3d729}]{GordonCWMRepository}. 
Since they use the standard multiplier
theorem followed by short integer subset-sum tests, we omit them here.

\subsection{Applications to signed difference sets}\label{sec:SDSnonexist}

We applied these methods to the
SDS database~\cite{GordonSDSRepository}, after updating it with the results of He and
Wu~\cite{HeWu2026}, which eliminated two-thirds of the previously open cases.
The computational search was organized according to the number of orbits of the
selected multiplier on the cyclic group underlying the character
contraction. The computations considered problems with at most 15 multiplier
orbits, eliminating 73 previously open cyclic SDS parameter sets.


The following theorem gives an example of how Theorem~\ref{thm:fixedineq} may
be applied.

\begin{theorem}\label{thm:147}
  No $\SDS(147,77,34)$ in $C_{147}$ exists.
\end{theorem}

\begin{proof}
  Write $C_{147} \cong C_{49} \times C_3$, and apply a nonprincipal character
  of the $C_3$ factor.  If such an SDS exists, we have
\[
E = \sum_{j \in C_{49}} e_j x^j \in \Z[\omega][C_{49}]
\]
satisfying $E E^{(-1)} = 43$.  Each $e_j$ comes from a ternary $C_3$ fiber, so 
$N(e_j) \in \{0,1,3,4\}$ by Lemma~\ref{lem:c3}.  

By Theorem~\ref{thm:mult2}, 43 is a multiplier.
Since $43 \equiv 1 \pmod 3$, it acts trivially on $\Z[\omega]$, while on $C_{49}$ it
acts by $j \longrightarrow 43j$.  The order of 43 mod 49 is 7, and its fixed
subgroup is
\[
F = \{ j: 43 j \equiv j \pmod {49} \} = \{0,7,14,21,28,35,42\}.
\]
The orbits of multiplication by $43$ outside of $F$ are each of size 7, consisting of cosets of $F$ $\{j+F\}$ for $j=1,2,\ldots,6$.

Note that Corollary~\ref{cor:normalize-multiplier} does not apply here, since
$\gcd(43-1,49) \neq 1$, so we only have
\[
E^{(43)} = \eta x^a E
\]
for some integer $a$ and sixth root of unity $\eta$.  
Applying augmentation to $E^{(43)}=\eta x^aE$ gives
$\varepsilon(E)=\eta\varepsilon(E)$.  But
$N(\varepsilon(E))=43$, so $\varepsilon(E)\ne0$ and hence $\eta=1$.
Iterating seven times now gives $x^{7a}E=E$.  If $7a\not\equiv0\pmod{49}$,
then $E$ is invariant under a nonidentity translation.  Its correlation at
that shift would equal its identity correlation $43$, contradicting
$EE^{(-1)}=43$.  Hence $7a\equiv0\pmod{49}$.
Since the image of multiplication by $43-1=42$ on $C_{49}$ is
$7\Z_{49}$, 
translating by $c$ such that $42c \equiv -a \pmod {49}$ removes the $x^a$.

The orbits of multiplication by $43$ outside of $F$ are invariant under translation by $F$, so 
Theorem~\ref{thm:fixedineq} holds.  Letting $q_F = \sum_{f \in F} N(e_f)$, each
of the seven fibers has norm at most 4 by Lemma~\ref{lem:c3}, so $q_F \leq 28$.
But then
\[
 N(\eps(E_F))=|F|q_F-(|F|-1)n \leq 7 \cdot 28 - 258 < 0,
\]
contradicting Theorem~\ref{thm:fixedineq}.
\end{proof}

\begin{corollary}
  No $\SDS(147,82,39)$ exists.
\end{corollary}

\begin{proof}
  The above argument used $n$, but not $k$ or $\lambda$.  This  $\SDS$ also has
  $n=43$, so the same proof applies.
\end{proof}



\subsubsection{The prime-order cases $m=43$ and $m=71$}\label{sec:m43_71}

The character problems with $m=43$ and $m=71$ are not efficiently
handled by the orbit-norm and fixed-subgroup arguments above.  In these
cases we use the reductions of the Eisenstein character equation
\[
        EE^{(-1)}=n
\]
modulo $1-\omega$ and modulo $2$.

Reduction modulo $1-\omega$ gives an equation in
$\F_3[C_m]$.  Reduction modulo $2$ gives
\[
        \Z[\omega]/2\Z[\omega]\cong\F_4,
\]
and hence an equation in $\F_4[C_m]$.  For $m=43$ and $m=71$ we have
\[
        m\mid 4^7-1,
\]
so $\F_{4^7}$ contains a primitive $m$th root of unity.  After extending
scalars to $\F_{4^7}$, evaluation at the $m$th roots of unity diagonalizes
cyclic convolution.  Thus the equation in $\F_4[C_m]$ becomes a
collection of scalar equations in $\F_{4^7}$.  Multiplier invariance and
Frobenius conjugacy reduce the number of independent Fourier coordinates
substantially.

\begin{theorem}
No $\SDS(129,89,10)$, $\SDS(129,97,18)$, or $\SDS(129,128,49)$ exists.
\end{theorem}

\begin{proof}
These parameters all have $m=43$ and $n=79$.
The finite-field
Fourier enumeration gives
$3\cdot129^2=49,923$
mod-$2$ possibilities.  These are converted back to multiplier-orbit
coefficient vectors over $\F_4$ and combined with the mod-$(1-\omega)$
solutions over $\F_3$.  The resulting compatible residue classes are
then lifted and tested using the exact equations in
$\Z[\omega][C_{43}]$.  No exact character solution survives.  
\end{proof}

\begin{theorem}
No $\SDS(213,201,2)$ or $\SDS(213,208,9)$ exists.
\end{theorem}

\begin{proof}
The case $m=71$, corresponding to $v=213$ and $n=199$, is treated in
the same way, again using $\F_{4^7}$ for the mod-$2$ Fourier
decomposition.  The exact lift has no surviving character solution.
\end{proof}

In both cases the finite-field calculation is used only to enumerate
necessary residue classes.  The final rejection is made using exact
Eisenstein-integer autocorrelation equations.

\section{Existence Results}

The above machinery may also be used to speed searches to discover new signed
difference sets and circulant weighing matrices.  In this section we use these
and other methods to show the existence of various parameters.

\subsection{New signed difference sets}\label{sec:SDSconstruct}

The same character equations are useful constructively because a character solution can be lifted back
to ternary fibers using the principal SDS data.  
Tables~\ref{tab:120_51_2} and \ref{tab:222_69_20} give the $\SDS(120,51,2)$ and
$\SDS(222,69,20)$, respectively as a collection of orbits in $K = G \times H$,
showing how the orbits fall in $G$ and $H$.  This makes the presentation more
compact, and indicates part of how the search space was cut down.
As in \cite{ArasuGordonZhang2021} we use $\br{x}_o$ to denote an orbit of size
$o$ generated by $x$.  
Orbits in {\bf bold} are in $P$, and the other orbits are in $N$.  The row and column
sums show the equations that the contractions of the SDS satisfy in the
corresponding subgroup.
This was not done for $\SDS(79,61,38)$, since $79$ is prime, so there are no nontrivial subgroups.

In each case the run was repeated with code used for the results
in~\cite{Gordon2023SDS}, doing ordinary contraction, confirming that these $\SDS$
are unique up to isomorphism.

\begin{theorem}
A  $\SDS(120,51,2)$ exists.
\end{theorem}

\begin{proof}
By Theorem~\ref{thm:mcfmult}, $7$ is a multiplier.
Here $n=49$ and $C_{120}\cong C_{40}\times C_3$.  
We first apply the principal and nonprincipal characters of the $C_3$
factor. After multiplier normalization, the principal contraction has only
eight possibilities. For each, the Eisenstein character equation
$E E^{(-1)} = 49$ is solved on $C_{40}$.  By Lemma~\ref{lem:c3}, the
principal and Eisenstein values determine each ternary $C_3$-fiber uniquely, so
every compatible pair of character solutions has at most one lift. The exact
search produces 48 normalized lifts, all passing the full $C_{120}$ correlation
test. The one affine equivalence class is given in Table~\ref{tab:120_51_2}.
\end{proof}


\begin{table}
\centering
\caption{$\SDS(120,51,2)$ orbits under multiplier $7$. Orbits in $P$ are in {\bf bold}.}
\label{tab:120_51_2}
\begin{tabular}{c||c|c|c||c}
 \multicolumn{4}{c}{\ \ \ $[3]$} \\ 
$[40]$ & $\br{ 0 }_{1}$  & $\br{ 1 }_{1}$  & $\br{ 2 }_{1}$ \\ \hline \hline
$\br{ 0 }_{1}$  & $\br{ 0 }_{1}$ & $\br{ 40 }_{1}$ & $\bbr{ 80 }_{1}$  & -1  \\ \hline
$\br{ 1 }_{4}$  & $\bbr{ 9 }_{4}$  & $\bbr{ 1 }_{4}$  &  & 8  \\ \hline
$\br{ 2 }_{4}$  &  & $\bbr{ 46 }_{4}$  &  & 4  \\ \hline
$\br{ 3 }_{4}$  &  &  &  & 0  \\ \hline
$\br{ 4 }_{4}$  &  &  & $\br{ 44 }_{4}$ & -4  \\ \hline
$\br{ 5 }_{2}$  & $\bbr{ 45 }_{2}$  & $\bbr{ 85 }_{2}$  & $\bbr{ 5 }_{2}$  & 6  \\ \hline
$\br{ 8 }_{4}$  & $\bbr{ 24 }_{4}$  &  &  & 4  \\ \hline
$\br{ 10 }_{2}$  &  & $\bbr{ 10 }_{2}$  &  & 2  \\ \hline
$\br{ 11 }_{4}$  &  &  &  & 0  \\ \hline
$\br{ 15 }_{2}$  & $\bbr{ 15 }_{2}$  & $\br{ 25 }_{2}$ & $\bbr{ 65 }_{2}$  & 2  \\ \hline
$\br{ 17 }_{4}$  &  &  & $\br{ 17 }_{4}$ & -4  \\ \hline
$\br{ 20 }_{1}$  & $\br{ 60 }_{1}$ &  & $\bbr{ 20 }_{1}$  & 0  \\ \hline
$\br{ 22 }_{4}$  &  & $\br{ 22 }_{4}$ & $\bbr{ 26 }_{4}$  & 0  \\ \hline
 &  10 &  5 &  2 & 
\end{tabular}
\end{table}

  \begin{theorem}
A    $\SDS(222,69,20)$ exists.
  \end{theorem}

  \begin{proof}
By Theorem~\ref{thm:mcfmult}, $7$ is a multiplier.
Here
$n=49$ and $C_{222} \cong C_{74} \times C_3$; multiplication by $7$ on $C_{74}$
has two fixed points and eight orbits of length $9$.  
The normalized Eisenstein search gives 32 character images, of which 10 admit
support/augmentation-compatible fiber assignments.  Four raw SDS lifts remain, forming one
affine equivalence class after direct verification, given in Table~\ref{tab:222_69_20}.
    
  \end{proof}

\begin{table}
\centering
\caption{$\SDS(222,69,20)$ orbits under multiplier $7$. Orbits in $P$ are in
  {\bf bold}.}
\label{tab:222_69_20}
\begin{tabular}{c||c|c|c||c}
 \multicolumn{4}{c}{\ \ \ $[3]$} \\ 
$[74]$ & $\br{ 0 }_{1}$  & $\br{ 1 }_{1}$  & $\br{ 2 }_{1}$ \\ \hline \hline
$\br{ 0 }_{1}$  & $\bbr{ 0 }_{1}$  & $\bbr{ 148 }_{1}$  & $\bbr{ 74 }_{1}$  & 3  \\ \hline
$\br{ 1 }_{9}$  &  & $\bbr{ 1 }_{9}$  & $\bbr{ 47 }_{9}$  & 18  \\ \hline
$\br{ 2 }_{9}$  &  &  &  & 0  \\ \hline
$\br{ 3 }_{9}$  & $\bbr{ 3 }_{9}$  &  &  & 9  \\ \hline
$\br{ 4 }_{9}$  &  & $\bbr{ 4 }_{9}$  & $\bbr{ 62 }_{9}$  & 18  \\ \hline
$\br{ 5 }_{9}$  & $\bbr{ 45 }_{9}$  &  &  & 9  \\ \hline
$\br{ 6 }_{9}$  & $\bbr{ 6 }_{9}$  &  &  & 9  \\ \hline
$\br{ 10 }_{9}$  &  &  &  & 0  \\ \hline
$\br{ 15 }_{9}$  &  &  &  & 0  \\ \hline
$\br{ 37 }_{1}$  & $\br{ 111 }_{1}$ & $\bbr{ 37 }_{1}$  & $\bbr{ 185 }_{1}$  & 1  \\ \hline
 &  27 &  20 &  20 & \end{tabular}
\end{table}

  \begin{theorem}
A    $\SDS(79,61,38)$ exists.
  \end{theorem}

  \begin{proof}
  This example was found by the ordinary multiplier-orbit search.  It is included because it is a new
cyclic SDS discovered in the same census, although unlike the other two constructions it does not
require a nonprincipal kernel character.

By Theorem~\ref{thm:mcfmult}, $23$ is a multiplier.
Since 79 is prime, there was no way to speed the search using subgroups, but
the exhaust still took seconds.
The SDS consists of the following orbits under multiplier 23:
\begin{eqnarray*}
P & = & \br{ 0 }_{1}  \cup \br{ 1 }_{3}  \cup \br{ 2 }_{3}  \cup \br{ 3 }_{3}
\cup \br{ 4 }_{3}   \cup \br{ 5 }_{3}  \cup \br{ 6 }_{3}  \cup \br{ 8 }_{3}  \cup \br{ 9 }_{3}
 \cup \br{ 10 }_{3}  \cup \br{ 12 }_{3} \\
&& \cup \br{ 15 }_{3}  \cup \br{ 17 }_{3}  \cup \br{ 20 }_{3}  \cup \br{ 22 }_{3}  \cup \br{ 24 }_{3}  \cup \br{ 34 }_{3} 
 \cup \br{ 37 }_{3}  \cup \br{ 41 }_{3}  \cup \br{ 47 }_{3},
\end{eqnarray*}
and $N = \br{ 27 }_{3}$.
  \end{proof}

\subsubsection{A construction from small complements}
\label{sec:small-complement}

We conclude with a construction of cyclic signed difference sets obtained
by viewing an SDS with one negative coefficient through the complement
of its positive support.  The construction uses a family of almost
difference sets of Daza Urbano et al.~\cite{DazaMartosTrujillo2022} arising from Singer difference
sets.

Let $G$ be an abelian group of order $v$.  For a subset $A\subseteq G$,
write
\[
  \delta_A(g)
   =\bigl|\{(a,b)\in A^2:a-b=g\}\bigr|,
\]
and let $\mathbf{1}_A$ denote the indicator function of $A$.  We say that $A$
is a {\em $(v,k,\lambda,t)$-almost difference set} if $\delta_A(g) = \lambda$ for
exactly $t$ nonzero elements of $G$, and $\delta_A(g) = \lambda+1$ for the
other $v-1-t$ nonzero elements.

Suppose that $D=P-\{0\}$
is a signed subset of $G$, and put
\[
        A=G\setminus P=\{0\}\cup B.
\]
When $P$ is large, the SDS equations can be expressed more economically
in terms of the small set $A$.

\begin{lemma}
\label{lem:small-complement}
Let $A=\{0\}\cup B\subseteq G$, with $|A|=r$, and put
\[
        P=G\setminus A,\qquad D=P-\{0\}.
\]
Then $D$ is a $(v,v-r+1,\lambda)$-SDS if and only if for all $g \neq 0$
\begin{equation}
\label{eq:small-complement}
 \delta_A(g)+\mathbf{1}_A(g)+\mathbf{1}_A(-g)
       =\lambda-v+2r+2.
\end{equation}

\end{lemma}

\begin{proof}
For $g\ne0$, since $P=G\setminus A$,
\[
        \delta_P(g)=v-2r+\delta_A(g).
\]
The coefficient of $g$ in
\[
        DD^{(-1)}=(P-0)(P^{(-1)}-0)
\]
is
\[
        \delta_P(g)-\mathbf{1}_P(g)-\mathbf{1}_P(-g).
\]
Since $\mathbf{1}_P(g)=1-\mathbf{1}_A(g)$ for $g\ne0$, this coefficient is
\[
        v-2r+\delta_A(g)-2+\mathbf{1}_A(g)+\mathbf{1}_A(-g).
\]
It is equal to $\lambda$ for every $g\ne0$ precisely when
\eqref{eq:small-complement} holds.
\end{proof}

The following immediate consequence is particularly useful.

\begin{corollary}
\label{cor:aligned-ads}
Let
\[
        A=\{0\}\cup B\subseteq G,\qquad |A|=r,
\]
and suppose that
\begin{equation}
\label{eq:ads-alignment}
        B\cap(-B)=\varnothing
\end{equation}
and
\begin{equation}
\label{eq:ads-low}
        \{g\ne0:\delta_A(g)=\mu\}=B\cup(-B),
\end{equation}
while $\delta_A(g)=\mu+1$ for all remaining nonzero $g$.
Then
\[
        (G\setminus A)-\{0\}
\]
is a
\[
        (v,v-r+1,v-2r+\mu-1)\text{-SDS}.
\]
\end{corollary}

\begin{proof}
By \eqref{eq:ads-alignment},
\[
  \mathbf{1}_A(g)+\mathbf{1}_A(-g)=
  \begin{cases}
    1,&g\in B\cup(-B),\\
    0,&g\notin B\cup(-B),
  \end{cases}
  \qquad g\ne0.
\]
Together with \eqref{eq:ads-low}, this gives
\[
        \delta_A(g)+\mathbf{1}_A(g)+\mathbf{1}_A(-g)=\mu+1
\]
for every $g\ne0$.  The result follows from
Lemma~\ref{lem:small-complement}.
\end{proof}

We now apply this observation to the Singer-type almost difference
sets constructed in~\cite{DazaMartosTrujillo2022}.  Their construction
starts with a Singer
\[
        (q^2+q+1,q+1,1)
\]
difference set $S_0= \{s_0,s_1,\ldots,s_{q}\}$ and, when $q\equiv1\pmod3$, projects it under
\[
 \phi: C_{q^2+q+1}\longrightarrow
       C_{(q^2+q+1)/3}.
\]
Exactly two elements have the same image.  Reorder $S_0$ so that they are $s_0$
and $s_1$, and translate it so that $\phi(s_0)=\phi(s_1) = 0$.
Let 
\[
D = \{d_1= 0,d_2 = \phi(s_2),\ldots,d_q = \phi(s_q)\}.
\]
Any nonzero $s \in C_{q^2+q+1}$ is representable in a unique way as $s_i-s_j$, since
$S_0$ is a difference set.  

Let $B = D\setminus\{0\}$.
Any $d \in C_{(q^2+q+1)/3}$ is
representable in three ways as $d_i - d_j$, the images of the representations of 
$d, d+(q^2+q+1)/3$, and $d+2(q^2+q+1)/3$, except for $B \cup (-B)$.
Those are only representable in two ways, since the representations 
$d-s_0$ and $d-s_1$, or $s_0-d$ and $s_1-d$, map to the same thing.
Thus, $D$ is a
\[
 \left(\frac{q^2+q+1}{3},q,2,2(q-1)\right)
\]
almost difference set~\cite[Theorem~1]{DazaMartosTrujillo2022}.

Put $B = D\setminus\{0\}$.  $B$ and $-B$ are disjoint, since if 
$\phi(s_i) = d_i = - d_j = -\phi(s_j)$,
then 
\[
\phi(s_i - s_0) = \phi(s_i - s_1) = \phi(s_0 - s_j) = \phi(s_1 - s_j)
\]
which contradicts $S_0$ being a Singer difference set.
Therefore Corollary~\ref{cor:aligned-ads} applies.

\begin{theorem}
\label{thm:singer-sds}
Let $q>4$ be a prime power with
\[
        q\equiv1\pmod3.
\]
Then there exists a cyclic signed difference set with parameters
\begin{equation}
\label{eq:singer-sds-parameters}
 \boxed{
 \left(
   \frac{q^2+q+1}{3},
   \frac{q^2-2q+4}{3},
   \frac{q^2-5q+4}{3}
 \right).}
\end{equation}
\end{theorem}

\begin{proof}
Let
\[
        v=\frac{q^2+q+1}{3}.
\]
By the construction above, there is an ADS $A=\{0\}\cup B\subseteq C_v$
of size $q$ satisfying
$B\cap(-B)=\varnothing$
and
\[
 \delta_A(g)=
 \begin{cases}
   2,&g\in B\cup(-B),\\
   3,&g\notin B\cup(-B),\quad g\ne0.
 \end{cases}
\]
Apply Corollary~\ref{cor:aligned-ads} with $r=q$ and $\mu=2$.
Then
\[
        ( C_v\setminus A)-\{0\}
\]
is an SDS with
\[
        k=v-q+1
          =\frac{q^2-2q+4}{3}
\]
and
\[
        \lambda=v-2q+1
          =\frac{q^2-5q+4}{3}.
\]
\end{proof}

The first few members of this family are
\[
\begin{array}{c|c}
 q & (v,k,\lambda)\\ \hline
 7  &(19,13,6)\\
 13 &(61,49,36)\\
 16 &(91,76,60)\\
 19 &(127,109,90)\\
 25 &(217,193,168)\\
 31 &(331,301,270)\\
 37 &(469,433,396).
\end{array}
\]




The small-complement formulation is more general than the Singer
construction used in Theorem~\ref{thm:singer-sds}.  Corollary
\ref{cor:aligned-ads} shows that any almost difference set satisfying
the alignment conditions \eqref{eq:ads-alignment} and
\eqref{eq:ads-low} gives an SDS with one negative coefficient.
Checking known SDS yields four satisfying Corollary~\ref{cor:aligned-ads}:
\[
(31,19,9), (53,40,27), (149,112,81), (373,280,207).
\]
It is likely a systematic search would find others, but we do not pursue that here.

\subsection{New circulant weighing matrices}\label{sec:properization}

In this section we show the existence of a proper $\CW(146,64)$ and some
infinite families.  With these results we update and correct the tables of
proper circulant weighing matrices given in \cite{ArasuGordonZhang2021} and 
\cite{Gordon2026RDS}.

\subsubsection{A proper $\CW(146,64)$}

An $n\times n$ circulant matrix satisfying $B B^T = kI$ with coefficients in
$\{-m,-m+1,\ldots,m\}$ is called an $\ICW_m(n,k)$.
We give a construction of a proper $\CW(146,64)$ using integer
circulant weighing matrices.  

\begin{theorem}\label{thm:146}
A proper $\CW(146,64)$ exists.  
\end{theorem}

\begin{proof}
Write
\[        C_{146}=C_{73}\times C_2
\]
and let $z$ generate the second factor.  If
\[
        A=X+zY\in \Z[C_{73}\times C_2]
\]
is a $\CW(146,64)$, then applying the two characters of $C_2$ gives
\[
        B=X+Y,\qquad D=X-Y,
\]
where
\[
        BB^{(-1)}=DD^{(-1)}=64.
\]
Since the coefficients of $X$ and $Y$ belong to $\{0,\pm1\}$, 
$B$ and $D$ are $\ICW_2(73,64)$'s.



By Theorem~\ref{thm:mult2} and Corollary~\ref{cor:normalize-multiplier},
some translates (not necessarily the same ones) of
$B$ and $D$
are fixed by multiplication by $2$.   
The orbits are:
\begin{equation}\label{eq:orbits73}
\br{0}_1, \br{1}_9,  \br{3}_9,  \br{5}_9,  \br{9}_9,  \br{11}_9,  \br{13}_9,
\br{17}_9,  \br{25}_9.
\end{equation}



A normalized $\ICW_2(73,64)$ therefore has the form
\[
        B=b_0+\sum_{i=1}^8 b_i O_i,
        \qquad b_i\in\{0,\pm1,\pm2\}.
\]
Changing sign if necessary, we may take $\epsilon(B)=8$.  The
augmentation and coefficient-norm equations are then
\[
        b_0+9\sum_{i=1}^8b_i=8
\]
and
\[
        b_0^2+9\sum_{i=1}^8b_i^2=64.
\]
It follows that
\begin{equation}\label{eq:tag1}
b_0=-1,\qquad
        \sum_{i=1}^8b_i=1,\qquad
        \sum_{i=1}^8b_i^2=7.
\end{equation}
There are $1400$ solutions of~(\ref{eq:tag1}).  Testing the group ring
condition
\[
        BB^{(-1)}=64
\]
leaves $32$ solutions.  Under the usual equivalence of ICWs these
fall into four classes.

Representatives of the four classes have coefficients of the orbits~(\ref{eq:orbits73}):
\begin{equation}\label{eq:tag2}
\begin{split}
 (-1,&1,-1,1,1,1,0,-1,-1),\\
 (-1,&0,0,0,1,2,0,-1,-1),\\
 (-1,&1,0,0,0,2,-1,0,-1),\\
 (-1,&-1,0,2,0,0,1,0,-1).
\end{split}
\end{equation}

These ICWs were obtained by the same orbit enumeration used for the
ICW searches in~\cite{ArasuGordonZhang2021}.

We tested all pairs of these $32$ images, allowing the $73$ possible
relative translations and an overall change of sign.  A pair $(B,D)$
lifts to a ternary element of $\Z[C_{146}]$ precisely when
\[
    X=\frac{B+D}{2},\qquad
    Y=\frac{B-D}{2}
\]
both have coefficients in $\{0,\pm1\}$.  
There are $112$ such lifts, of which $96$ are proper.

For example, in terms of orbits of $C_{73}$ under multiplication by 2,
two of the images are: 
\[
B = \br{5}_9 + 2 \br{11}_9 - \br{0}_1  - \br{1}_9   - \br{3}_9 
\]
and
\[
D = \br{3}_9 + 2 \br{17}_9 - \br{0}_1  - \br{1}_9   - \br{5}_9.
\]
Therefore we have
\[
X = \frac{B+D}{2} =  \br{11}_9 + \br{17}_9 - \br{0}_1  - \br{1}_9
\]
and 
\[
Y = \frac{B-D}{2} =  \br{5}_9 + \br{11}_9 - \br{3}_9  - \br{17}_9.
\]


In terms of $C_{73} \times C_2$, we have
\[
P = \left( \br{11}_9 \cup  \br{17}_9 \right) \times \{0\} \cup \left( \br{5}_9 \cup  \br{11}_9 \right) \times \{1\} 
\]
and
\[
N = \left( \br{0}_1 \cup  \br{1}_9 \right) \times \{0\} \cup \left( \br{3}_9 \cup  \br{17}_9 \right) \times \{1\} 
\]

Direct calculation verifies that the
corresponding group ring element
\[
    A=\sum_{h\in P}h-\sum_{h\in N}h
\]
satisfies
\[
    AA^{(-1)}=64.
\]

Moreover, the differences between elements of $P\cup N$ generate
$C_{146}$, so 
$A$ is proper.
  
\end{proof}

Theorem 3 of Arasu et al.~\cite{ArasuKotsireasKoukouvinosSeberry2010} gives an
extension of a construction by Arasu and Dillon:

\begin{theorem}\label{thm:akks}
Let $v$ be odd and let $m>1$.  If a $\CW(v,k)$ exists, 
then there also exists a $\CW(2vm,4k)$.
\end{theorem}

It was not noted in that paper, but the following corollary is easy to see:

\begin{corollary}\label{cor:properization}
The $\CW(2vm,4k)$ in Theorem~\ref{thm:akks} is proper.
\end{corollary}

\begin{proof}
Let $G=C_{2vm}$ have generator $g$, and consider a $\CW(v,k)$ as an element 
$A \in \Z[G]$. 
Then the support of $A$ is in $\br{g^{2m}}$.
The construction defines
\[
B = (1+g^{vm})A + g (1-g^{vm})A,
\]
which by an easy computation satisfies $B B^{(-1)} = 4k$.
The four parts of $B$ are in cosets 
$\br{g^{2m}}$,
$g^m \br{g^{2m}}$,
$g \br{g^{2m}}$,
$g^{m+1} \br{g^{2m}}$.
Since $v$ is odd, these are disjoint.  Pick any $g^{2mi} \in A$.
Then $g^{2mi}$ and $g^{2mi+1}$ are both in $B$, so $B$ is proper.
\end{proof}

Thus if a $\CW(v,k)$ exists with $v$ odd, we get an infinite family
$\CW(2vm,4k)$ of proper circulant weighing matrices.

\subsubsection{Correction to the tables of proper circulant weighing matrices}\label{sec:proper-table-correction}

The tables of known proper circulant weighing matrices in
\cite[Table~11]{ArasuGordonZhang2021} and \cite[Table~7]{Gordon2026RDS} contain an
error in their use of the Kronecker product construction.  If proper matrices
$\CW(n_1,k_1)$ and $\CW(n_2,k_2)$ are combined by that construction, the usual argument
that the product is proper requires $\gcd(n_1,n_2)=1$.  In the two tables this
coprimality condition was inadvertently dropped when several sporadic examples were
extended to families of multiples.  Thus the displayed families cannot, by themselves,
justify all of the entries claimed there.

\begin{table}[htbp]
\centering
\caption{Known infinite families with $k \leq 18^2$.  Unless otherwise noted,
  all orders exist when $m \geq 1$ and $cm \geq k$.}
\label{tab:properizations}
\small
\begin{tabular}{lllr}
$k$    & Orders & Source     & Conditions on $m$     \\ \hline \hline
$2^2$   &   $2m$     &  \cite{eh}          &                                 \\   \hline
$4^2$   &   $14m$   & $\CW(7,4)$                   &                            \\   \hline
$6^2$   &   $26m$   & $\CW(13,9)$                  &                              \\ 
             &   $48m$   & \cite{ss13}                  &                             \\   \hline
$8^2$   &   $42m$   & $\CW(21,16)$                 &                             \\  
             &   $62m$   & $\CW(31,16)$                 &                          \\   \hline
$10^2$   &   $62m$  & $\CW(31,25)$                 &                              \\   
             &   $66m$  & $\CW(33,25)$                 &                               \\
             &   $142m$ & $\CW(71,25)$                 &                    \\   \hline
$12^2$  &   $182m$ & $\CW(91,36)$                 &         $m>1$ \cite{barbier}   \\
             &   $336m$ & $\CW(7,4) \times \CW(48m,36)$                 &  $\gcd(m,7)=1$         \\   \hline
$14^2$   &   $114m$ & $\CW(57,49)$                 &                              \\
             &   $174m$ & $\CW(87,49)$                 &                              \\  \hline
$16^2$   &   $146m$ & $\CW(73,64)$                 &                           \\
              &   $254m$ & $\CW(127,64)$                &                           \\
             &   $434m$ & $\CW(217,64)$                &           $m=1$ open       \\   \hline
$18^2$   &   $182m$ & $\CW(91,81)$                 &                                    \\
              &   $242m$ & $\CW(121,81)$                &                                    \\
              &   $624m$ & $\CW(13,9) \times \CW(48m,36)$                 &  $\gcd(m,13)=1$         \\   \hline
\end{tabular}
\end{table}

We re-audited every entry in those tables against explicit representatives and independent
constructions.  Most of the affected parameters are nevertheless proper by other
constructions (in particular, 
Corollary~\ref{cor:properization},
or by explicit matrices in the
current database).  In the range of the tables, $v<1000$ and $k \leq 19^2$,
all of the matrices are known to exist except two: $\CW(182,144)$ was shown not to exist
in \cite{barbier}, and $\CW(434,256)$ remains open.

Table~\ref{tab:proper-cw-revised} replaces the two earlier tables for $n<1000$ and
$k\le 19^2$.  As before, an expression $cm$ means all multiples of $c$ in the indicated
range for which $cm\ge k$; a star on an entry indicates an additional condition on $m$,
given in Table~\ref{tab:properizations}.  Note that $\CW(342m,14^2)$ in the
earlier tables was removed, since those are covered by $\CW(114m,14^2)$.  The 
new entries are $\CW(146,64)$ (Theorem~\ref{thm:146} above),
$\CW(342,49)$, $\CW(242,81)$, and $\CW(729,81)$ from \cite{sitjar}, and
$\CW(364,81)$ from \cite{barbier}.
Sitjar in \cite{sitjar} answered a question from \cite{ArasuGordonZhang2021} by showing that
proper $CW(q^d-1,q^{d-1})$ exist for every prime power $q$ and odd $d \geq 3$.

\begin{table}[htbp]
\centering
\caption{Revised list of known proper $\CW(n,k)$ with $n<1000$ and
  $k\le19^2$. A star on an entry indicates a condition on $m$, given in
  Table~\ref{tab:properizations}}
\label{tab:proper-cw-revised}
\small
\begin{tabular}{@{}c p{0.82\textwidth}@{}}
$k$ & Known orders $n$ \\
\hline
$2^2$  & $2m,\ 7$ \\
$3^2$  & $13,\ 24,\ 26$ \\
$4^2$  & $14m,\ 21,\ 31,\ 62,\ 63$ \\
$5^2$  & $31,\ 33,\ 62,\ 71,\ 124,\ 142$ \\
$6^2$  & $26m,\ 48m,\ 91,\ 168,\ 182$ \\
$7^2$  & $57,\ 87,\ 114,\ 171,\ 342$ \\
$8^2$  & $42m,\ 62m,\ 73,\ 127,\ 146,\ 217,\ 254,\ 434,\ 511$ \\
$9^2$  & $91,\ 121,\ 182,\ 242,\ 312,\ 364,\ 728$ \\
$10^2$ & $62m,\ 66m,\ 142m,\ 217,\ 231,\ 434,\ 497,\ 868,\ 994$ \\
$11^2$ & $133,\ 665$ \\
$12^2$ & $182m^*,\ 273,\ 336m^*,\ 403,\ 546,\ 744,\ 806,\ 819$ \\
$13^2$ & $183,\ 549$ \\
$14^2$ & $114m,\ 174m,\ 399,\ 609,\ 798$ \\
$15^2$ & $403,\ 429,\ 744,\ 806,\ 858,\ 923$ \\
$16^2$ & $146m,\ 254m,\ 273,\ 341,\ 434m^*,\ 511,\ 651,\ 682,\ 819,\ 868,\ 889$ \\
$17^2$ & $307$ \\
$18^2$ & $182m,\ 242m,\ 624m^*,\ 847$ \\
$19^2$ & $381$ \\
\end{tabular}
\end{table}

Databases containing all of existence results of this paper is available at
\cite{GordonCWMRepository} and \cite{GordonSDSRepository}.  They
contain json files with each set of parameters considered,
with the existence status (``All'', ``Yes'', ``No'' or ``Open''),
the $P$ and $N$ sets for any known sets, and a comment on how or where the result
was obtained.  There are also python files and jupyter notebooks
to facilitate reading the
database and working with the contents.

\section*{Use of AI tools}
In the course of this research, the author used OpenAI's ChatGPT-5.6 Sol to
assist in exploring mathematical approaches, writing and debugging
computational searches, checking explicit constructions and calculations, and
preparing the manuscript. The author independently verified the mathematical
arguments and computational results reported here and assumes full
responsibility for the correctness and content of the paper.

\bibliography{cw_sds}
\bibliographystyle{plainurl}

\end{document}